\documentclass[12pt]{article}

\usepackage{amsmath}

\usepackage{epsf}

\usepackage{indentfirst}
\usepackage{latexsym}
\usepackage{amssymb}
\usepackage[dvips]{graphicx}
\usepackage{flafter}
\usepackage{caption2}
\usepackage{textcomp}
\usepackage{supertabular}
\usepackage{longtable, booktabs}

\usepackage{multirow}

\usepackage{hhline}
\usepackage{bigstrut,bigdelim}

\usepackage{rotating}
\usepackage{multicol}
\usepackage{multirow}
\usepackage{makeidx} 
\usepackage{epsfig}
\usepackage{fancyhdr}       

\newif\ifger

\gerfalse

\newtheorem{theorem}{Theorem}[section]

\newtheorem{lemma}[theorem]{Lemma}

\def\S{\mathcal{S}}
\def\P{\mathcal{P}}
\def\L{\mathcal{L}}
\def\C{{\mathfrak C}}

\def\G1{G^{\C}}

\def\al{\alpha}
\def\be{\beta}

\def\lam{\lambda}

\def\Soc{{\rm Soc}}
\def\Aut{{\rm Aut}}
\def\Out{{\rm Out}}

\newcommand{\Fix}{{\rm Fix}}

\newcommand{\PSL}{{\rm PSL}}

\def\al{\alpha}

\def\al{\alpha}
\def\be{\beta}

\def\Fix{{\rm Fix}}

\def\PSL{{\rm PSL}}

\def\Soc{{\rm Soc}}

\begin{document}
	\baselineskip=19pt

\title{Line-transitive linear spaces and Suzuki groups $Sz(q)$}
\author{ Haiyan Guan$^1$, Yong Yang$^2$ and Shenglin Zhou$^{3,}$\footnote{This work is
supported by the National Natural Science Foundation
of China (Grant No.12671026). } \\
 {\small\it 1. Three Gorges Mathematical Research Center, China Three Gorges University,}\\
 {\small\it  Yichang, Hubei, 443002, P. R. China}\\
 {\small\it 2. Department of Mathematics, Texas State University, San Marcos, TX 78666, USA}\\
  {\small\it  3. School of Mathematics, South China University of Technology,}\\
{\small\it  Guangzhou, Guangdong, 510640, P. R. China}
\date{}
 }

\maketitle

\date
\begin{abstract} This paper is a further contribution to the classification of line-transitive
finite linear spaces. Let $\S$ be a non-trivial finite linear space admitting an automorphism group $G$, with $Sz(q)\unlhd G\leq \Aut(Sz(q)),$   where $q=2^{2m+1}$ and $m\geq1,$  then $G$ does not act line-transitively on $\S$.


\medskip \noindent{\bf MR(2020) Subject Classification} 05B05, 05B25, 20B15, 20B25
\end{abstract}

\section{Introduction}

A non-trivial  linear space $\S$  is an incidence structure, consisting of a set of points $\P$ and a set of lines $\L,$ such that any two points are
incident with exactly one line, any point is incident with at least two lines and any line  
  with at least three points.
We always identify each line with the set of points incident with it, and assume $\S$ to be finite; we write $|\P|=v$ and $|\L|=b.$ This paper is concerned with  $\S$ with a line-transitive automorphism group. This implies that every line has the same line-size, say $k,$ and $\S$ is also a $2$-$(v,k,1) $ design.  Let $r$ be the number of lines through a point, then
\begin{equation*}
v-1 = r(k-1),\qquad bk = vr,\qquad b \ge v.\end{equation*}
The last inequality is Fisher's inequality.

Let $\S=(\P,\L)$ be a nontrivial $2$-$(v,k,1) $ design.
  It is well-known that if the automorphism group
 $G$ of $\S$ is line-transitive, then  $G$ is also point-transitive (\cite{Block1967}). Lots of results have already been devoted to the study of linear spaces admitting a line-transitive automorphism group.
 Camina and Praeger proved in \cite{CaminaPraeger2001} that the $2$-$(v,k,1) $ designs admitting a   line-transitive automorphism group $G$ can be reduced to three cases: i)\, $G$ is of affine type; ii)\, $G$ has a point-intransitive minimal normal subgroup; iii)\,  $G$ is almost simple, in the sense that there is a simple transitive normal group $L$ in $G$ whose centralizer is trivial, so that $ L\leq G \leq \Aut(L).$
  This result inspired a research program
to classify the almost simple line-transitive linear spaces. In \cite{CNPalternating}, Camina, Neumann and Praeger  gave a complete classification when the socle of $G$ is a finite alternating
group,  and   laid out a blueprint for further work on almost simple line-transitive linear
spaces. This followed  a number of other classification results for the almost simple case,
namely for the sporadic groups (\cite{CaminaSpiezia2000}), for classical groups (\cite{CGZlarge,GN2007,liu 2003c}),
for some simple groups of Lie type of low rank (\cite{LLM01,L2003,LZLF,LLGree,LLL2019,ZLL}).

The existence of line-transitive $2$-$(v,k,1) $ designs whose automorphism group $G$ has socle isomorphic to the Suzuki group
$Sz(q)$ has long been a prominent open problem \cite[Problem 14.46]{Notebook26}.
There are some partial results on it. For example, Liu proved in \cite{L2003} that the Suzuki group $Sz(q)$ itself cannot act line-transitively on a non-trivial finite linear space. Then the authors of  \cite{LLL2019} discussed the existence of the finite linear spaces admitting a point-primitive line-transitive automorphism group  whose socle $L$ is the Suzuki group $Sz(q)$, and also gave the possibilities of the point-stabilizer, the line-stabilizer of $L$, and the parameters of the linear space.
 This paper resolves this open question, and the main result is the following:

\begin{theorem}\label{mt} Let $\S=(\P, \L)$ be a non-trivial   linear space, and $G$ be an automorphism group of $\S$, with $Sz(q)\unlhd G\leq \Aut(Sz(q)),$   where $q=2^{2m+1}$ and $m\geq1.$  Then $G$ does not
act line-transitively on $\S$.
\end{theorem}

Section 2 contains some preliminary results. The proof of Theorem 1.1 is
given in Section 3.

\section{Preliminary results}

The Suzuki groups $Sz(q)$ form an infinite family of simple groups of Lie type. It is defined in \cite{MS1960,MS62} as the subgroup of $GL(4, q)$ over $K=GF(q)$, where
  $q=2^{2m+1}$, $m\geq1$. Let $\pi$ be the unique automorphism of $K$ such that $\pi^2(\mu)=\mu^2$ for $\mu\in K$, namely $\pi(\mu)=\mu^{2^{m+1}}$. Let
$\mu,\nu \in K$, and $\xi \in K^*$, let

 $$S(\mu,\nu) =\left(
\begin{array} {cccc}
1&0&0&0\\
\mu&1&0&0\\
\nu&\pi(\mu)&1&0\\
\mu^2 \pi(\mu)+\mu\nu+\pi(\nu)&\mu\pi(\mu)+\nu&\mu&1\\
\end{array}
\right),$$
and $$M(\xi)=\left(
\begin{array} {cccc}
\xi^{1+2^m}&0&0&0\\
0&\xi^{2^m}&0&0\\
0&0&\xi^{-2^m}&0\\
0&0&0&\xi^{-1-2^m}\\
\end{array}
\right),
\quad
T=\left(
\begin{array} {cccc}
0&0&0&1\\
0&0&1&0\\
0&1&0&0\\
1&0&0&0\\
\end{array}
\right).$$

Then $Sz(q)=\langle F, H, T \rangle$, where $F=\{S(\mu,\nu)\, |\, \mu,\nu \in K\}$, and $H=\{M(\xi)\, | \,\xi \in K^* \}$.

In the following, we assume  that $G$ is a  group with   $\Soc(G)=Sz(q),$  where $q=2^{2m+1}>2$.  Let $L:=Sz(q),$  then
 $$ L\trianglelefteq G \cong Sz(q):Z_f \leq \Aut (L)=Sz(q):Z_{2m+1},$$ where $Z_{2m+1}\cong \langle\sigma \rangle$, and $\sigma$ is the automorphism of $Sz(q)$: $(\mu_{ij})\mapsto (\mu_{ij}^2)$. 
	Every power of $\sigma$ centralizes the standard subgroup $\mathrm{Sz}(2) \cong C_5 \rtimes C_4$.

The group $Sz(q)$ is a nonabelian simple group of order $q^2(q^2+1)(q-1).$   Write
	\[
	w(t) = (t^2+1)(t-1),\qquad \rho = \sqrt{2q}, \qquad e=2m+1.
	\]
	Then $|L| = q^2 w(q).$ Let $p$ be a prime divisor of $|Sz(q)|$,  then $p=2$, $p\mid(q +\rho+1)$, $p\mid(q -\rho +1)$ or $p\mid(q-1)$, respectively.  Let $U_1\cong Z_{q+ \rho+1}$ and $U_2\cong Z_{q- \rho+1}$,  be two Hall subgroups of $L$, and let $U_0=H\cong Z_{q-1}$. In the following,  we collect some useful results about Suzuki groups.

\begin{lemma}\label{maxsz} {\rm(\cite[Theorem 7.3.3]{BHR}, \cite[Chapter XI, Remarks 3.12 e)]{finitegroup})} \, Every maximal subgroup of $L=Sz(q)$ either is isomorphic  to $Sz(q_0)$ with $q=q_0^{n}$, where $q_0\neq 2$ and $n$ is a prime, or is conjugate to $FH=[q^2]: Z_{q-1}$, $N_L(H)=D_{2(q-1)}$, $N_L(U_1)=Z_{q+\rho+1}:Z_4$ or $N_L(U_2)=Z_{q-\rho+1}:Z_4$, where $\rho = \sqrt{2q}.$
\end{lemma}

	\begin{lemma}\label{sylow}{\rm \cite[Lemma 2.3]{LLM01}}\quad
		Let $P$ be a Sylow $p$-subgroup of $L=Sz(q).$
		\begin{itemize}
  \item [(i)] If $P =F$, then $N_L(P)=FH.$
  \item [(ii)]If $P\leq H$, then $N_L(P)=N_L(H).$
  \item [(iii)]If $P\leq U_i$, then $N_L(P)=N_L(U_i)$, where $i=1$ or $2.$
\end{itemize}
	\end{lemma}

 Moreover, we also have the following standard properties of Suzuki groups, see \cite[ Lemmas 3.2--3.4]{FXG} and \cite[Theorem 4.1]{MS62}.
 \begin{lemma}\label{pos} Let $L=Sz(q),$ $q\geq 8.$ Then
 \begin{enumerate} 
 	\item The involutions of $L$ form one conjugacy class, of size $w(q)$.  $F$ is a Sylow $2$-subgroup of $L$ with $|F| = q^2$, its center $Z(F)$ is elementary abelian of order $q$, and its nonidentity central elements are exactly its involutions. Distinct Sylow $2$-subgroups intersect trivially.
 	
 	\item   A subgroup of order $5$ has the normalizer equal to $N_L(U_i) $ containing it, where $i=1$ or $2.$ 
 	
 	\item If $U$ is cyclic of order $4,$ and $F^g$ is the unique Sylow $2$-subgroup containing $U$, where $g\in L,$ then
 	\begin{equation*}
 		N_L(U) = C_L(U) = U Z(F^g),\qquad |N_L(U)| = 2q.
 		\label{eq:1.3}
 	\end{equation*}
 In particular, $N_L(U)/U$ is elementary abelian.	
 \end{enumerate}
  \end{lemma}

Let $G$ and $B$ be the finite groups acting transitively on the finite set $\Omega,$ with 
 $B$  a normal subgroup
in a group $G.$ Then the triple $(G,B,\Omega)$ is said to be exceptional if the diagonal of $\Omega\times \Omega$ is
the only common orbit of $B$ and $G$ in their actions on $\Omega\times \Omega$.
In \cite{GMS2003},  Guralnick,   M$\ddot{u}$ller, and  Saxl  studied such actions, and obtained  the following result:

\begin{lemma}\label{exceptional}{\rm \cite[Theorem 1.5(c)]{GMS2003}}\quad Let $A$ be a primitive permutation group of almost simple type on $\Omega$, and $L=Sz(q)\unlhd   A \leq \Aut(Sz(q)),$ where $q=2^{2m+1}$, $m\geq1.$ Suppose there are subgroups
	$B$ and $G$ of $A$ with $B \unlhd  A$ and $G/B$ cyclic, such that $(G,B,\Omega)$ is exceptional. Let
	$M$ be a point stabilizer in $A.$ Then one of the following holds:
	\begin{itemize}
		\item [(i)] $M \cap L = Sz(q_0),$ $q_0^n=q$ with  a prime $n\neq 5 $ and $n\neq 2m+1;$
		
		\item [(ii)] $M \cap L $ is the normalizer of a Sylow 5-subgroup of $L$.
	\end{itemize}
	
\end{lemma}

The following result which first proved by Gill \cite{GN2007} is fundamental in the proof of Theorem \ref{mt}.

\begin{lemma}\label{onlyalmost}{\rm \cite[Lemma 26]{GN2007}}\quad
	Suppose a group $G$ acts line-transitively on a linear space $\S=(\P,\L)$;
	suppose further that $B$ is a normal subgroup of  $G$ which is not line-transitive
	on $\S$; finally suppose that $|G : B| = t,$  a prime. Then either $\S$ is a projective
	plane or $(G,B,\P)$ is exceptional.
\end{lemma}

It is known from the proof of \cite[Lemma 26]{GN2007} that $B$ is point-transitive if  $(G,B,\P)$ is exceptional, and $B$ is not point-transitive if $\S$ is a projective
plane (in Lemma \ref{onlyalmost}).

	\section{Proof of   Theorem \ref{mt}}
	We shall first state one result  from \cite{GN2007}. 
	
	\begin{lemma}\label{inv}{\rm(\cite[Lemma 16]{GN2007})} Let $G$ be a line-transitive automorphism group of the nontrivial linear space with $v$ points, and let $\lambda$ be a line, $g\in G $ be an involution and write  $g^G$ for the conjugacy class of $g$ in $G$. Then the following inequality holds:
		\begin{equation*}
			k-1 \le \frac{v\,|g^G \cap G_\lambda|}{|g^G|}.
			\label{eq:1.2*}
		\end{equation*}	
	\end{lemma}

	Now we proceed to prove Theorem \ref{mt}.
	
		\textbf{Proof of Theorem \ref{mt}.}  Suppose for the contrary that $G=Sz(q):\langle a\rangle $ is line-transitive on a linear space $\S=(\P,\L)$, where $\langle a\rangle \leq \langle \sigma \rangle.$ If $L=Sz(q)$ is line-transitive, then by \cite[Proposition 3.1]{L2003}, Theorem \ref{mt} holds. Thus, we assume that $L$ is not line-transitive. Since $\Out(L)\cong Z_{e}$ is solvable, it has a composition series such that each  factor group is cyclic of prime order. Therefore there exist subgroups $B$ and $C$ such that
	$$L=Sz(q)\unlhd B \lhd C\unlhd G \leq \Aut(Sz(q)),$$  here $|C:B| =t $    is a prime,
	$C$ is line-transitive, but $B$ is not line-transitive. Since $C$ is line-transitive, we may assume that $G=C$.   According to  \cite[Theorem A]{GN07}, $\S$ cannot be a projective plane, then $B$ is  point-transitive and $(G, B, \P)$ is exceptional by Lemma  \ref{onlyalmost}.

	Let $f = |G:L|$, so $1 < f $ and $f\mid e$. Set $a = \sigma^{e/f}$, and $G = L \rtimes \langle a \rangle$.

	\medskip
	 {\it Step 1}.  $G_{\lam}\leq B$ for every line $\lam\in\L$, and $L$ is point-transitive.

	\medskip
	If  $G_{\lam}\nleq B$ for a line $\lam\in\L$, then  $G=BG_{\lam}$ for $|G:B|$ is a prime, which implies that $B$ is line-transitive, a contradiction.  Thus  $\Fix_{\L}(g)=\emptyset$ and  $|\Fix_{\P}(g)|\leq 1 $ for $g\in G\backslash B,$ here  $\Fix_{\L}(g)$ is the set of
	   fixed lines of $g,$  and  $\Fix_{\P}(g)$ is the set of  fixed points of $g.$ Since $B$ is point-transitive, we have $$\sum_{g\in aB}|\Fix_{\P}(g)|=\sum_{\be\in \P}|G_{\be}\cap aB |=\sum_{\be\in \P}|B_{\be}|=\sum_{\be\in \P}\frac{|B|}{v}=|B|.$$  Hence $|\Fix_{\P}(g)|=1$ for $g\in aB.$ Let $\Fix_{\P}(a)=\{\al\},$ then $\langle a \rangle\leq G_{\al},$ it follows that $L$ is point-transitive for $G = L \rtimes \langle a \rangle$.

	{\it Step 2}.
	$L_{\al}:=L \cap G_{\al} \lesssim N_L(U_i) $$(i=1$ or $2), $ or $ Sz(q_0), $ where $N_L(U_i) $ is the normalizer of a Sylow 5-subgroup, $q_0^{n}=q$ and $n$ is a prime.
	\medskip

	In fact, if $G\leq\Aut(\S)$ acts point-primitively, then $L_{\al} $ is either $Sz(q_0)$ where $q_0^{n}=q$ and $n$ is a prime, or  $N_L(U_i)$ which is  the normalizer of a Sylow 5-subgroup by Lemmas \ref{maxsz}, \ref{sylow}   and \ref{exceptional}.
	
	Now suppose that $G\leq\Aut(\S)$ acts imprimitively on $\P$.
	Then $\P$ has a non-trivial maximal partition of imprimitivity. Let $\C=
	\{C_1, C_2,\cdots, C_d\}$ be the partition  of $\P,$ with $|C_i|=c$ for all
	$1\leq i\leq d$, so that $v=cd$.  Owing to the maximality of $\C$, $G$ acts primitively on $\C,$ and so $(G, B, \C)$ is exceptional by \cite[Lemma 3.5]{GMS2003}. Assume without loss generality that $\al \in C_1$, then $G_{\al} < G_{C_1} .$
	Thus $L_{\al}\leq L_{C_1}  \cong N_L(U_i)$, or $Sz(q_0)$ again by Lemmas \ref{maxsz}, \ref{sylow}   and \ref{exceptional}.

	\medskip
	{\it Step 3}.  $L_{\lam}=L \cap G_{\lam}\lesssim FH=[q^2]: Z_{q-1}.  $ 
	\medskip
	
 Let $\lam\in\L,$   $J = L_\lambda  $ and $M=L_{\al}.$   
 Let \(d\) be the number of \(L\)-orbits on \(\mathcal L\). Since \(G\) is line-transitive and \(L\unlhd G\), these orbits have equal size \(|L|/|J|\),  \(d\mid f\)
 and
 \begin{equation}
 	v = \frac{|L|}{|M|},\qquad b = \frac{d|L|}{|J|},\qquad k(k-1) = \frac{(v-1)|J|}{d|M|}.
 	\label{eq:2.2}
 \end{equation}
 If $J=L,$ then $L\in G_{\lam},$ and $\lam^L=\lam.$ Therefore, we have $k=v$ by the point-transitivity of $L.$ Hence, $J\lneq L.$ 
 Note that $f$ is odd, then all involutions of $G$ lie in $L,$ 
 and form a single conjugacy class. Let $g\in G$ be an involution. By Lemma \ref{inv},
 \begin{equation}
 	k-1 \le  \frac{v\,|g^G \cap G_\lambda|}{|g^G|}=\frac{q^2\iota(J)}{|M|},
 	\label{eq:2.3}
 \end{equation}
 where   $\iota(J)$ be the number of involutions of $J$.
According to   Step 2, $v$ is even,  which implies that  $r$ is odd and $k$ is even for $r(k-1)=v-1$. Then
 \[
 |J|_2 = |M|_2\,k_2 \ge 8,
 \] for $k(k-1) = \frac{(v-1)|J|}{d|M|},$ here $u_2$  denote the $2$-part of the positive integer $u.$
 Then  by applying Lemma \ref{maxsz} recursively,  we have that $J$ is isomorphic  to a proper subfield subgroup $Sz(q_0),$ where  $q_0\neq 2,$  or a subgroup of  $FH=[q^2]: Z_{q-1}.$ 
 
 If $J\cong   Sz(q_0),$  then  
 \[
|J|= q_0^2 w(q_0),\qquad \iota(J) = w(q_0).
 \]
 Combining \eqref{eq:2.2} and \eqref{eq:2.3} yields
 \[
 \frac{(q^2 w(q) - |M|)q_0^2 w(q_0)}{d |M|^2}
 \le \frac{q^2 w(q_0)}{|M|}\left(\frac{q^2 w(q_0)}{|M|} + 1\right).
 \]
 Then
 \begin{align*}
 	w(q) &\le d\left(\frac{q}{q_0}\right)^2 w(q_0) + \frac{d|M|}{q_0^2} + \frac{|M|}{q^2} \\
 	&< f\left(\frac{q}{q_0}\right)^2 \bigl(w(q_0)+1\bigr) + 1 \\
 	&= f q^2\left(q_0 - 1 + \frac{1}{q_0}\right) + 1 < f q^2 q_0 + 1,
 \end{align*} for $|M|<q^2$ by  Step 2   and the fact $d \le f.$ 
 Since $q = q_0^n$ for an odd integer $n \ge 3$, we have $e \ge 9$ and
 \[
 \frac{q}{q_0} \ge 2^{2e/3} > e+1.
 \]
 Hence $q-1 > eq_0 \ge fq_0$, which contradicts to the fact
 \[
 w(q) = q^2(q-1) + (q-1) < f q^2 q_0 + 1.
 \]

 \medskip
 {\it Step 4}. 	$L_{\al}=L \cap G_{\al} \cong N_L(U_i) $$(i=1$ or $2),$ with $5\mid |N_L(U_i)|.$
 \medskip
 
 According to  Step 3, $J$   is isomorphic  to  a subgroup of  $FH=[q^2]: Z_{q-1}.$ It implies that $5\nmid|J|.$ 
 Let \(P\cong Z_5\) be a subgroup of 
\(\mathrm{Sz}(2)\cong Z_5:Z_4\). Since \(a\) centralizes \(\mathrm{Sz}(2)\), it centralizes
\(P\). By Step 1, \(\alpha\) is the unique point fixed by \(a\). Thus, for
every \(g\in P\), the point \(\alpha^g\) is also fixed by \(a\), and hence
\(\alpha^g=\alpha\). Therefore
$
P\leqslant G_\alpha\cap L=M,
$
 $\Fix_{\L}(P)=\emptyset,$  and thus $\Fix_{\P}(P)=\{\al\}.$ For $N_L(P)$  fixes $\Fix_{\P}(P),$ we have $N_L(P) \le M$. Note that   $N_L(P)$ is a maximal  in $L,$ so
 \begin{equation*}
 	M = N_L(P) = U_i : Z_4, \qquad i=1\quad or\quad 2. 
 	\label{eq:2.4}
 \end{equation*}
 In particular, all cyclic subgroups of order $4$ in $M$ are conjugate in $M$, and each is self-normalizing in $M$.

 	\medskip
 {\it Step 5} (final contradiction).  
Let $U \cong C_4$ be the subgroup of $\mathrm{Sz}(2) \le M$ centralized by $a$, then $F$ be the unique Sylow $2$-subgroup of $L$ containing $U$ and $ N_L(U) = U Z(F) $ by Lemma \ref{pos}(iii). Set
 \[
 \Delta = \mathrm{Fix}_{\mathcal{P}}(U),\qquad N = N_L(U) = U Z(F).
 \]
  If $U^g\leq M$ for some $g\in G, $ then $U^g$ is a Sylow $2$-subgroup of $M$ for $|M|_2=4$ by
  Step 4. It follows that there exists an element $t\in M$ such that $U^t=U^g.$ 
  Let $\be\in\Delta, $ then there exists an element  $g\in L $ such that $\beta^g =  \alpha  $
  for $L$ is point-transitive, then $g^{-1}Ug \le M.$ Thus 
  there also exists $t \in M$ such that $(gt)^{-1}U(gt) = U$. It implies that $gt \in N$ and $ \alpha = \beta^{gt}$. So $N$  is transitive on $\Delta.$ Now consider the action of $N$ on $ \Delta,$ we have $N_{\al}=N\cap M=N_M(U)=U.$ Then $$ |\Delta|=|N|/|U|=\frac{q}{2}.$$
  Since $U \trianglelefteq N$ and it is also the kernel of the action on $\Delta,$ then $ N/U \cong Z(F)/(U \cap Z(F))$ 
 and $N/U$ is an elementary abelian $2$-group acting regularly on $\Delta$ by Lemma \ref{pos}.
 
 Since \(a\) centralizes \(U\), we have \(a\in N_G(U)\), so \(a\)
preserves \(\Delta\). Also, \(|\Delta|\geq 4\). If there is a line $\lam $ containing  $\Delta,$ then
 $a$ would fix $\lam,$  contradict to Step 1. Thus $\lam\cap \Delta\neq \Delta $ for every $\lam \in\L.$ 
 
 Let  $\lambda$ be the line such that $|\lam\cap\Delta| \geq 2$, then 
   $U \le J = L_\lambda$. Since $J$  has a normal Sylow $2$-subgroup $Q$, and $J/Q$ is cyclic of order $j$, where $j \mid q-1$. Since $U\leq Q $ and $F$ be the unique Sylow $2$-subgroup of $L$ containing $U,$ we have $Q \le F$. Define
 \[
 x= |Q \cap Z(F)|,\qquad y = |Q : Q \cap Z(F)|.
 \]
 Thus $|J| = xyj$. Since $N$ is a $2$-group and $Q $ is the unique Sylow $2$-subgroup of $L_{\lam}$, we have $N \cap L_{\lam}\le Q $. Therefore
 \[
 N \cap L_{\lam} = N \cap Q  = U\bigl(Q  \cap Z(F)\bigr),\qquad |N \cap L_{\lam}| = 2x.
 \]
 Here $|U \cap Z(F)| = 2$. Since $|\Delta \cap \lam|\geq2 ,$   then $N_{\Delta \cap \lam}=N \cap L_{\lam },$ thus   $|N_{\Delta \cap \lam}|=2x$.
 Let $\be_1,\be_2\in \Delta \cap \lam,$ then there exists $g\in N$ such that $\be_1^g=\be_2$ for $N$ is transitive on $\Delta,$  and also $\be_2^g=\be_1$ for  $N/U$ is an elementary abelian $2$-group acting regularly on $\Delta.$ It follows that $g\in  L_{\lam},$ thus $g\in N_{\Delta \cap \lam} $, and hence $N_{\Delta \cap \lam}$ is transitive on $\Delta \cap \lam $. 
 Since  $N_{\Delta \cap \lam}/U\leq  N/U$ and  $N/U$ is an elementary group acting regularly on $\Delta $,  we know that $N_{\Delta \cap \lam}/U$ is  also  semiregular, and therefore
 \[
 |\Delta \cap \lam| = \frac{x}{2}.
 \]
 
 Let $\L_{\Delta}=\{\Delta \cap\lam:|\Delta \cap\lam|\geq 2,\lam\in\L\}.$  
 Since \(G\) is line-transitive and \(L\unlhd G\),
 the structure $(\Delta,\L_{\Delta })$ forms a 
 linear space with $v_0 = q/2$ points, and line-size $k_0 = x/2 \ge 2$. Let $r_0$ be the number of its lines through a point. Fisher's inequality gives $r_0 \ge k_0.$ If $r_0=k_0,$ then $v_0 = k_0(k_0-1) + 1$ is odd, a contradiction for $v_0$ is even. Thus $r_0 \ge k_0 + 1$, hence
 \[
 v_0 - 1 = r_0(k_0-1) \ge k_0^2 - 1.
 \]
 Consequently
 \begin{equation}
 	x \le \sqrt{2q} = \rho.
 	\label{eq:2.5}
 \end{equation}

 Recall that $y=|Q : Q \cap Z(F)|.$  If $y=1,$ then  $Q\leq Z(F),$  which is impossible for $U\leq Q$ but $U \nless Z(F).$  Thus $y\geq2.$  Note that 
 the involutions in $J$ are exactly the nonidentity elements of $Q \cap Z(F)$, so $\iota(J) = x-1$. Denote $|M| = 4s,$  then $4s\leq 4(q+\rho+1)<q^2$ for $q\geq 8.$ By Lemma \ref{inv},  
 \[
 k - 1 \le z := \frac{(x-1)q^2}{|M|}=\frac{(x-1)q^2}{4s}.
 \]
 Then \[k(k-1) = \frac{(v-1)|J|}{d|M|}\leq z(z+1)=\frac{(x-1)q^2}{4s}\Bigl(\frac{(x-1)q^2}{4s}+1\Bigr),\]
 it implies that
 \[
yj\,(|L| - 4s) \le d q^4\left(\frac{(x-1)^2}{x} + \frac{4s}{q^2}\cdot\frac{x-1}{x}\right)< d q^4 (x-1)
 \]
for $|J|=xyj .$   Thus
 \begin{align*}
 	2\bigl(|L| - 4s\bigr) &< d q^4 (x-1) \\
 	&\le e q^4 (\rho-1) \\
 	&\le q^4 (\rho-1)^2 \\
 	&< 2(q-1) q^4 
 \end{align*} for $yj \ge 2$,  and $d \le f \le e<e+1\leq2^{(e+1)/2}=\rho.$ 
 On the other hand,
 \[
 |L| - 4s = q^4(q-1) + q^2(q-1) - 4s > q^4(q-1)
 \]
for $4s < q^2$. This is a contradiction.

  $\hfill\square$
	
		\textbf{Acknowledgements.} The authors would like to thank Professor Huiling Li at Zhejiang University for suggesting this topic and valuable comments on the original version of this paper.

\end{document}